\documentclass[11pt,a4paper]{article}
\usepackage[T1]{fontenc}
\usepackage[utf8]{inputenc}
\usepackage{amsmath,amssymb,amsthm}
\usepackage{amscd}
\usepackage[margin=28mm,headheight=15pt]{geometry}
\usepackage{fancyhdr}
\usepackage[hidelinks]{hyperref}
\hypersetup{pdftitle={Parameter independence for perfectoid Hilbert-Kunz multiplicity and signature}}
\allowdisplaybreaks[1]
\begin{document}
\thispagestyle{plain}
\begin{center}
{\LARGE\bfseries Parameter independence for perfectoid\\[3pt]
Hilbert-Kunz multiplicity and signature\par}
\vspace{0.5cm} Guocheng Dai, Xiaoyan Yang\\
School of Mathematical Sciences, Sichuan Normal University,
Chengdu 610068, P.R. China\\
School of Science, Zhejiang University of Science and Technology, Hangzhou 310023\\
E-mails: ggcdai@163.com, yangxy@zust.edu.cn
\end{center}

\begin{abstract}
Let $R$ be a complete Noetherian local domain of mixed characteristic $(0,p)$ with perfect residue field. For every finite-length $R$-module, we prove that its normalized length after perfectoid base change is independent of the parameters beginning with $p$. This gives parameter independence of perfectoid Hilbert--Kunz multiplicity and perfectoid signature. We bound the lengths of the image and cokernel of a presentation matrix using finitely many relations. Additivity then gives convergence because the target lengths agree. We apply this argument to nested regular subrings and to roots of the defining equations of a reduced complete intersection, then use first Koszul homology to isolate a minimal component.
\end{abstract}

\section{Introduction}

In characteristic $p>0$, Frobenius gives intrinsic numerical measures of singularities. For an $\mathfrak m$-primary ideal $I$ in a $d$-dimensional Noetherian local ring $(R,\mathfrak m)$, the Hilbert--Kunz multiplicity
\[
e_{\mathrm{HK}}(I)=\lim_{e\to\infty}\ell_R(R/I^{[p^e]})/p^{ed},\quad I^{[p^e]}=(i^{p^e}:i\in I)
\]
exists by Monsky [7]. For unmixed $R$, the equality $e_{\mathrm{HK}}(\mathfrak m)=1$ characterizes regularity [6, 9]. A related invariant, the $F$-signature, measures the asymptotic proportion of free summands in Frobenius pushforwards [4]. Tucker [14] proved existence of the defining limit for $F$-finite local rings. Both invariants play a role in the study of singularities via tight closure [3].

In mixed characteristic, Cai, Lee, Ma, Schwede and Tucker [2] defined perfectoid analogues using Scholze's theory of perfectoid spaces [8] and the perfectoidization functor of Bhatt and Scholze [1]. Their construction starts with a system of parameters beginning with $p$. Changing the parameters changes both the construction of the tower and the base over which one measures length. They conjectured that the resulting multiplicities and signature are independent of this choice, see [2, Conjecture 8.1].

For parameter ideals, the perfectoid Hilbert--Kunz multiplicity equals the Hilbert--Samuel multiplicity [2, Corollary 4.0.18]. The transformation rule in [2, Section 6] also gives parameter independence of signature for certain finite quotient singularities of index prime to $p$. The question arises again for divisor pairs [10, Section 18].

A composition series does not immediately reduce the problem to the residue field: tensoring with a perfectoid algebra may introduce kernels. We instead fix a presentation and compare the image and cokernel of its matrix over the two towers. Since their lengths sum to the length of the target, upper bounds for both suffice.

We study this question for a complete Noetherian local domain $(R,\mathfrak m,k)$ of dimension $d$ and mixed characteristic $(0,p)$ with $k$ perfect. Choose a system of parameters 
$\textbf{\emph{x}}=(p,x_2,\ldots,x_d)$. Then $R$ is finite over the Noether--Cohen normalization $A=W(k)[[x_2,\ldots,x_d]]$. For $q_n=p^n$, choose compatible roots and set

\[
A_n=A[p^{1/q_n},x_2^{1/q_n},\ldots,x_d^{1/q_n}],\quad X=(\bigcup_n A_n)^{\wedge}.
\]

The hat denotes $p$-adic completion. For a finite reduced torsion-free $A$-algebra $T$ and a finite-length $T$-module $M$, set

\[
B_X(T)=(T\otimes_A X)_{\mathrm{perfd}},\quad h_X(T,M)=\lambda_X(B_X(T)\otimes_T M).
\]

Here $\lambda_X$ denotes normalized length over $X$. Perfectoidization is discrete in this setting [1, Theorem 10.11]. We use its universal property [1, Proposition 8.5] throughout. If $\mathfrak m_A^bM=0$, a surjection $(T/\mathfrak m_A^bT)^s\twoheadrightarrow M$ gives $h_X(T,M)<\infty$ by \eqref{eq:5} and Corollary 3.2.

\smallskip
\noindent\textbf{Theorem A.} Let $Y$ denote the tower obtained from a second system 
$\textbf{\emph{y}}=(p,y_2,\ldots,y_d)$ in $R$. For every finite length $R$-module $M$ one has

\begin{equation}\label{eq:1}
h_X(R,M)=h_Y(R,M).
\end{equation}

To see how Theorem A applies to the two invariants, put $B=B_X(R)$ and let $\mathcal I_X$ consist of those $b\in B$ for which the $R$-linear map $R\to B$, $1\mapsto b$, does not split. For $\sqrt I=\mathfrak m$, the definitions in [2, Section 4] give
\[
 e_{\mathrm{perfd}}^{\textbf{\emph{x}}}(I;R)=h_X(R,R/I),\quad
 s_{\mathrm{perfd}}^{\textbf{\emph{x}}}(R)=\lambda_X(B/\mathcal I_X).
\]
The first equality gives parameter independence immediately. For the second, Section~\ref{sec:applications} expresses the length as a limit of differences of $h_X$ on finite-length modules.

The two normalizations need not contain one another. We connect them through a third parameter system $\textbf{\emph{z}}$ with tower $Z_R$. Each equality in
\[
 h_X(R,M)=h_{Z_R}(R,M)=h_Y(R,M)
\]
will follow from a comparison on a reduced complete intersection having $R$ as a minimal component.

Section~\ref{sec:length} explains how almost isomorphisms preserve normalized length. Section~\ref{sec:degree} establishes the degree formula for a fixed tower. In Section~\ref{sec:nested} we use finite relations to compare towers over nested regular subrings. Section~\ref{sec:roots} applies the same argument to roots of the defining equations of a reduced complete intersection. Section~\ref{sec:component} isolates a minimal component by Koszul homology and completes the proof of Theorem A. Section~\ref{sec:applications} treats both invariants and computes them for $W(k)[[u,v]]/(v^n-pu)$, including $p\mid n$.

\section{Normalized length and almost-zero errors}\label{sec:length}

We use normalized length as in [11, Appendix 2] and [12, Section 2]. For a finite-length $A_n$-module $V$,
\[
 \lambda_X(X\otimes_{A_n}V)=\frac{\ell_{A_n}(V)}{[A_n:A]}
 =p^{-nd}\ell_{A_n}(V).
\]
For example, $\lambda_X(X/\mathfrak m_AX)=1$, whereas $\lambda_X(X/\mathfrak m_{A_n}X)=p^{-nd}$. We use additivity, continuity for directed unions and continuity for filtered systems of surjections of finite normalized length [2, Proposition 2.2.6]. Modulo $p^b$, the completed tower is the union of the finite levels.

To compare normalized lengths on modules killed by a power of $\mathfrak m_A$, it suffices to treat modules presented at a finite level. Indeed, for $X^s/K$ with $\mathfrak m_A^bX^s\subseteq K$ we have
\[
 X^s/K=\varinjlim_{K_0} X^s/K_0,\quad
 \mathfrak m_A^bX^s\subseteq K_0\subseteq K,
\]
where $K_0$ runs over finitely generated submodules. Each quotient descends to a finite level: retain the relations from $\mathfrak m_A^bX^s$ and lift the remaining coefficients modulo $p^b$. Continuity for surjections gives the formula for $X^s/K$, and directed unions give the general case.

If $T$ is a domain finite over $A$ and containing $A$, its residue field $k'$ is finite separable over $k$. The ring $T$ is local by henselianity. Lifting the residue map for the finite \'etale extension of Witt rings gives $A'=W(k')[[x_2,\ldots,x_d]]$ inside $T$. For $X'=A'\otimes_A X$ we have

\begin{equation}\label{eq:2}
B_X(T)\simeq B_{X'}(T),\quad \lambda_X(N)=[k':k]\lambda_{X'}(N).
\end{equation}

Here $N$ is an $X'$-module killed by a power of $\mathfrak m_{A'}$. The first assertion follows from $T\otimes_{A'}X'\cong T\otimes_A X$. For the second, put $A'_n=A'\otimes_A A_n$. A composition series of a finite-length $A'_n$-module $V$ gives
\[
 \ell_{A_n}(V)=[k':k]\,\ell_{A'_n}(V),
\]
since each simple factor is $k'$. Since $X'\otimes_{A'_n}V\cong X\otimes_{A_n}V$, both lengths have weight $p^{-nd}$, so the preceding reduction over $X'$ proves \eqref{eq:2}. See also [2, Remark 6.0.2].

For the terminology of almost ring theory we follow [13, Section 2]. For a perfectoid ring $P$ put $\mathfrak a_P(g)=\ker(P\to(P/g)_{\mathrm{perfd}})$. We use its image modulo $p^b$, an idempotent ideal. A module killed by it is almost zero. A map is an almost isomorphism if its kernel and cokernel are almost zero. For a map $X\to P$ of perfectoid rings, functoriality gives $\mathfrak a_X(g)P\subseteq\mathfrak a_P(g)$. Thus for $0\ne g\in A$ an $\mathfrak a_P(g)$-almost zero module killed by a power of $\mathfrak m_A$ has normalized $X$-length zero by [2, Proposition 4.0.10]. In this setting the exact sequence
\[
 0\to\ker u\to L\xrightarrow{u}N\to\operatorname{coker}u\to0
\]
gives $\lambda_X(L)=\lambda_X(N)$ whenever $u$ is an almost isomorphism.

Let $E$ be a finitely presented finite $P$-algebra, finite \'etale after inverting $g$. Put $C=E_{\mathrm{perfd}}$, $P_b=P/p^bP$ and $C_b=C/p^bC$. By [1, Theorem 10.9], $C_b$ is almost finite projective over $P_b$. In the presence of an action making the cover a $G$-torsor there, the ordinary map

\begin{equation}\label{eq:3}
C_b\otimes_{P_b} C_b\longrightarrow\prod_{\sigma\in G} C_b,\quad c\otimes d\longmapsto(c\,\sigma(d))_\sigma .
\end{equation}
is an almost isomorphism by [1, Definition 10.6 and Remark 10.7]. The same remark gives the comparison with invariants. In particular, for the trivial group and a generic isomorphism the map $P_b\to C_b$ itself is an almost isomorphism. This use of ordinary tensors does not require $C$ to be free of $p$-torsion.

Let $u:L\to N$ have kernel and cokernel annihilated by an idempotent ideal $J$. For $\alpha,\beta\in J$, multiplication by $\alpha$ maps $N$ into $\operatorname{im}u$, and multiplication by $\beta$ on $L$ factors through $L/\ker u$. The composite
\[
 v:N\xrightarrow{\alpha}\operatorname{im}u
 \xrightarrow{\sim} L/\ker u\xrightarrow{\beta} L
\]
satisfies
\(u\circ v=\alpha\beta\,1_N, v\circ u=\alpha\beta\,1_L.\)
These identities survive tensoring with any module. For an equivariant $u$, if $J$ is generated by fixed scalars, choosing $\alpha,\beta$ among them makes $v$ equivariant. The identities then restrict to invariants. In either case $J^2=J$ gives an almost isomorphism.
For the kernel calculation in Section~\ref{sec:degree}, recall that if $F$ is almost flat and $u:L\to N$ has image $I$, then
\[
 \operatorname{Tor}_1(N/I,F)\longrightarrow I\otimes F\longrightarrow N\otimes F
\]
has almost zero first term. Together with right exactness applied to $\ker u\to L\to I\to0$, this shows that tensoring with $F$ preserves exactness at $L$ up to an almost zero error.

\noindent\textbf{Lemma 2.1.} Let $A^+=A[[f_1,\ldots,f_c]]$ and form $X^+$ by adjoining compatible roots of the extra variables as well. Let $\rho:X^+\to X$ set these roots equal to zero. For $g\in A^+$ with $g_0=\rho(g)\ne0$, put $J=\mathfrak a_{X^+}(g)$. For $K=\mathfrak m_A^N$ we have
\[
 \overline{\rho(J)}=\mathfrak a_X(g_0),\quad
 \inf_{E\subseteq J\ \mathrm{finitely\ generated}}\lambda_X(X/(K,\rho(E)))=0 .
\]
Here the bar denotes $p$-adic closure. The case $c=0$ allows $\rho$ to be the identity.

\noindent\textit{Proof.} By [1, Section 7] and [2, Section 2.4], $X^+/J$ is the perfectoidization of $X^+/gX^+$. Quotienting by the closed ideal generated by all the chosen roots of the $f_i$ preserves perfectoidness [2, after Example 2.4.2]. On $X^+$ this quotient is $X$, as one sees modulo each $p^b$ at finite levels. On $X^+/J$ the result is $X/\overline{\rho(J)}$. Maps from this quotient to any perfectoid ring correspond to maps from $X$ killing $g_0$, proving the first assertion. Since $p^N\in K$, the closure has no effect modulo $K$. Now $X/(K,\rho(J))$ has length zero by [2, Proposition 4.0.10]. The quotients by $(K,\rho(E))$ form a filtered system of surjections with this colimit. Continuity gives the infimum.

\section{The degree formula for a fixed tower}\label{sec:degree}

Throughout this section the domains under consideration are finite extensions of $A$, and $[U:T]$ denotes the degree of the corresponding fraction field extension.
\smallskip

\noindent\textbf{Proposition 3.1.} Let $A\subseteq T\subseteq T'$, $B=B_X(T)$, and $B'=B_X(T')$. For any $B$-module $N$ of finite normalized length killed by a power of $\mathfrak m_A$ one has

\begin{equation}\label{eq:4}
\lambda_X(B'\otimes_B N)=[T':T]\,\lambda_X(N).
\end{equation}

\noindent\textit{Proof.}
We first compute lengths over $X$, then compare $T$ and $T'$ in a common Galois extension. For a finite extension of domains $A\subseteq U$, put $C=B_X(U)$. For any $X$-module $N$ with the same length and torsion bounds, we claim
\begin{equation}\label{eq:5}
\lambda_X(C\otimes_X N)=[U:A]\lambda_X(N).
\end{equation}
First take $N=X/L$ with $\mathfrak m_A^bX\subseteq L$ and $L$ finitely generated. Let $f$ be the residue degree of $U$. Since $X'$ in \eqref{eq:2} is free of rank $f$ over $X$, we have $\lambda_{X'}(X'/LX')=\lambda_X(X/L)$. Applying [2, Proposition 4.0.16] over $X'$ gives
\[
 \lambda_X(C/LC)=f[U:A']\,\lambda_{X'}(X'/LX')
 =[U:A]\,\lambda_X(X/L).
\]
For arbitrary $L$ containing $\mathfrak m_A^bX$, take the filtered union of its finitely generated subideals $L_i$ containing $\mathfrak m_A^bX$. Both $X/L_i$ and $C/L_iC$ have surjective transition maps, so the equality passes to the limit by [2, Proposition 2.2.6].

Choose $0\ne g\in A$ such that $U[1/g]$ is finite \'etale over $A[1/g]$.
For a short exact sequence $0\to N'\to N\to N''\to0$ with
$\mathfrak m_A^bN=0$, the Tor sequence gives

\[
 \operatorname{Tor}_1^X(C,N'')\to C\otimes_X N'
 \to C\otimes_X N\to C\otimes_X N''\to0.
\]
Since $p^bN''=0$, the Tor term is almost zero by [2, Proposition 2.4.9(a)].
Its image in $C\otimes_X N'$ is also killed by $\mathfrak m_A^b$, hence has normalized length zero by [2, Proposition 4.0.10]. Thus
$N\mapsto\lambda_X(C\otimes_X N)$ is additive, and a cyclic filtration
proves \eqref{eq:5} for finitely generated modules.
For arbitrary $N$, the images of $C\otimes_X N_0$ for finitely generated $N_0\subseteq N$ exhaust $C\otimes_X N$. The same Tor sequence shows that passage to each image preserves length. Hence
\[
 \lambda_X(C\otimes_X N)=\sup_{N_0}\lambda_X(C\otimes_X N_0)
 =[U:A]\sup_{N_0}\lambda_X(N_0)=[U:A]\lambda_X(N).
\]
Now let $U$ be the integral closure of $A$ in a finite Galois extension of $\operatorname{Frac}A$ containing $\operatorname{Frac}T'$. It is finite over $A$ by excellence. Let $G$ be the Galois group and $H$ the subgroup fixing $\operatorname{Frac}T$. After inverting some $0\ne g\in A$, the extensions $U/A$ and $U/T$ are respectively $G$- and $H$-torsors. Indeed, generic freeness gives finite locally free covers of positive rank, and the torsor identities hold after clearing denominators.
The finite $B$-algebra $B\otimes_T U$ is finitely presented by base change. Its perfectoidization is $C$, since compatible maps from $B$ and $U$ to a perfectoid ring amount to compatible maps from $X$ and $U$.
For the next comparison work modulo $p^b$ with $p^bN=0$, retaining the same symbols for the quotient rings. This leaves every tensor product with $N$ unchanged. Write $J$ for the image of $\mathfrak a_X(g)$. Since $JB\subseteq\mathfrak a_B(g)$ modulo $p^b$, both covers give almost isomorphisms with respect to $J$. Let $C_\sigma$ denote $C$ with right action $c\cdot b=c\sigma(b)$. Then
\begin{equation}\label{eq:7}
\begin{aligned}
 C\otimes_X B &\simeq_a C\otimes_X C^H
 \simeq_a (C\otimes_X C)^H
 &\simeq_a \Big(\prod_{\sigma\in G} C\Big)^H
 \cong\prod_{\sigma H\in G/H} C_\sigma .
\end{aligned}
\end{equation}
Indeed $B\to C^H$ is an almost isomorphism by [1, Remark 10.7 and Theorem 10.9]. For the second comparison write
\[
 0\to C^H\to C\xrightarrow{c\mapsto(hc-c)_h}\prod_{h\in H}C.
\]
By almost flatness, the map from $C\otimes_X C^H$ to the kernel of the tensored differential is an almost isomorphism. This kernel is $(C\otimes_X C)^H$, with $H$ acting only on the second factor. For the third comparison take invariants in \eqref{eq:3} as in Section~\ref{sec:length}. The action on the second tensor factor permutes the coordinates by right translation. The composite sends $c\otimes b'$ to $(c\sigma(b'))_{\sigma H}$ and respects the right $B$-actions.
Tensoring \eqref{eq:7} over $B$ with $N$ gives an almost isomorphism
\[
C\otimes_X N\ \simeq_a\ \prod_{\sigma H\in G/H} C_\sigma\otimes_B N .
\]
The $X$-linear isomorphism $C_\sigma\otimes_B N\to C\otimes_B N$ sends $c\otimes n$ to $\sigma^{-1}(c)\otimes n$. It is well defined since $\sigma^{-1}(c\sigma(b))=\sigma^{-1}(c)b$. Thus the $[T:A]$ factors have equal normalized length, and
\begin{equation}\label{eq:8}
[U:A]\lambda_X(N)
=\lambda_X(C\otimes_X N)
=[T:A]\lambda_X(C\otimes_B N).
\end{equation}
Set $N'=B'\otimes_B N$. It has finite normalized length by \eqref{eq:5}, since $B'\otimes_X N\twoheadrightarrow N'$. Applying \eqref{eq:8} to $(T,N)$ and $(T',N')$ gives
\[
 [U:T]\lambda_X(N)=\lambda_X(C\otimes_B N)
 =\lambda_X(C\otimes_{B'}N')=[U:T']\lambda_X(N').
\]
The middle equality is associativity of tensor products. Cancelling $[U:T']$ proves \eqref{eq:4}.

\smallskip
\noindent\textbf{Corollary 3.2.} Let $L$ be a finite reduced torsion-free $A$-algebra, with minimal prime quotients $L_j$. For any finite length $L$-module $M$,

\begin{equation}\label{eq:9}
h_X(L,M)=\sum_j h_X(L_j,L_j\otimes_L M).
\end{equation}\\
Moreover, if $r$ is the generic rank of $L$, then $\lambda_X(B_X(L)\otimes_X N)=r\lambda_X(N)$ for every $X$-module $N$ as in \eqref{eq:5}.

\noindent\textit{Proof.} Every minimal component dominates $A$ since nonzero elements of $A$ are nonzerodivisors on $L$. The reduced generic fiber is a product of fields. Thus $L\to\prod_j L_j$ is an isomorphism after inverting some nonzero $g\in A$. Put $P=B_X(L)$ and $E=P\otimes_L\prod_j L_j$. This finite, finitely presented $P$-algebra satisfies
\[
 E_{\mathrm{perfd}}\cong\prod_j B_X(L_j)
\]
by the universal property and orthogonal idempotents. The trivial-group case of almost purity gives $P/p^b\simeq_a E_{\mathrm{perfd}}/p^b$. For $b$ large enough, tensor over $L$ with $M$ to obtain \eqref{eq:9}. Tensor over $X$ with $N$ for the rank formula, using \eqref{eq:5} and $\sum_j[L_j:A]=r$. In each case the errors have length zero by [2, Proposition 4.0.10].

\smallskip
\noindent\textbf{Corollary 3.3.} Let $A\subseteq D_0\subseteq T$ and let $D_0$ be regular with residue field $k$. For every finite length $D_0$-module $V$,

\begin{equation}\label{eq:10}
\lambda_X(B_X(T)\otimes_{D_0}V)=[T:D_0]\,\ell_{D_0}(V).
\end{equation}

\noindent\textit{Proof.} By \eqref{eq:4} it suffices to take $T=D_0$. Write $L(V)$ for the left side. By [2, Corollary 4.0.18] and Cohen--Macaulayness, $L(D_0/Q)=\ell_{D_0}(D_0/Q)$ for each parameter ideal $Q$, including the maximal ideal. Right exactness and a composition series give $L(V)\le\ell_{D_0}(V)$. Choose a parameter ideal $Q\subseteq\operatorname{Ann}_{D_0}V$ and an exact sequence $0\to V'\to(D_0/Q)^a\to V\to0$. Then
\[
 a\ell_{D_0}(D_0/Q)\le L(V')+L(V)
 \le\ell_{D_0}(V')+\ell_{D_0}(V)=a\ell_{D_0}(D_0/Q).
\]
Equality follows for $V$, including when $D_0$ is ramified.

\section{Parameter independence for nested regular subrings}\label{sec:nested}

Suppose $A\subseteq D\subseteq R$ are finite inclusions, with $D$ an unramified complete regular local ring of residue field $k$. Choose a regular system of parameters $p,y_2,\ldots,y_d$ in $D$, so that $D=W(k)[[y_2,\ldots,y_d]]$. Use the corresponding tower $Y$ with levels $D_n$. In particular $D_n$ is regular with uniformizer $p^{1/q_n}$ in its coefficient ring, residue field $k$, and degree $p^{nd}$ over $D$. No compatibility between $X$ and $Y$ is imposed.

The two comparisons below use the same observation. If a finite tuple spans all but a small part of a module, its images do the same in every quotient. We first explain how to estimate the length of the span from finitely many relations.

\noindent\textbf{Lemma 4.1.} Let $D_i^\circ\to S_i$ be compatible maps of direct systems of rings indexed by positive integers. Put $T=\varinjlim_i D_i^\circ$. Let $N_i$ be a compatible system of $S_i$-modules and fix a $T$-linear map $N\to\varinjlim_i N_i$. Let $L,L_i$ be nonnegative additive length functions over $T,S_i$, respectively, finite on the rings and modules under consideration. Assume $L$ is continuous for filtered systems of surjections of finite length. For each finite matrix $\Delta$ over $T$, lift its entries to a common $D_j^\circ$ and write $\Delta_i$ for the resulting matrix over $S_i$ for $i\ge j$. Assume
\begin{equation}\label{eq:matrixlimit}
 \lim_i L_i(\operatorname{coker}\Delta_i)=L(\operatorname{coker}\Delta).
\end{equation}
Let $z$ be a finite tuple in $N$ and let $z_i$ represent its image at all sufficiently large stages. Then
\begin{equation}\label{eq:error}
 \limsup_i L_i(N_i)\le L(Tz)+\limsup_i L_i(N_i/S_i z_i).
\end{equation}
In particular, if the last term can be made arbitrarily small by choosing $z$, then $\limsup_i L_i(N_i)\le L(N)$.

\noindent\textit{Proof.} Write $Tz=T^m/K$. For a finitely generated submodule $K_0\subseteq K$, let $\Delta$ be a matrix whose columns generate $K_0$. These finitely many relations hold at a common stage, so for all large $i$ we have an exact sequence
\[
 \operatorname{coker}\Delta_i\longrightarrow N_i\longrightarrow N_i/S_i z_i\longrightarrow0.
\]
By \eqref{eq:matrixlimit} this gives \eqref{eq:error} with $L(T^m/K_0)$ in place of $L(Tz)$. Take the infimum over $K_0$, using continuity along the surjections $T^m/K_0\twoheadrightarrow T^m/K_1$ for $K_0\subseteq K_1\subseteq K$.

Now let $P\to\varinjlim_i P_i$ be $T$-linear, with compatible surjections $P^s\twoheadrightarrow N$ and $P_i^s\twoheadrightarrow N_i$ over $T$ and $S_i$, respectively. For a finite tuple $w$ in $P$, let $w_i$ represent its image and let $z$ be the images of its $s$ copies in $N$. Then
\[
 (P_i/S_iw_i)^s\twoheadrightarrow N_i/S_i z_i.
\]
Since $Tz\subseteq N$, \eqref{eq:error} gives
\begin{equation}\label{eq:quotient-bound}
 \limsup_i L_i(N_i)\le L(N)+s\limsup_i L_i(P_i/S_iw_i).
\end{equation}
Let $\mu:P^v\to P^u$ and $\mu_i:P_i^v\to P_i^u$ be compatible with $P\to\varinjlim_i P_i$. Write $I,F$ and $I_i,F_i$ for their images and cokernels. Exactness of filtered colimits gives comparison maps $I\to\varinjlim_i I_i$ and $F\to\varinjlim_i F_i$. Apply \eqref{eq:quotient-bound} to the surjections $P_i^v\twoheadrightarrow I_i$ and $P_i^u\twoheadrightarrow F_i$. If $\limsup_i L_i(P_i/S_iw_i)$ can be made arbitrarily small, then
\[
 \limsup_i L_i(I_i)\le L(I),\quad \limsup_i L_i(F_i)\le L(F).
\]
If the target lengths converge to $L(P^u)$, additivity in $0\to I_i\to P_i^u\to F_i\to0$ gives
\[
 \liminf_i L_i(F_i)\ge L(P^u)-L(I)=L(F).
\]
Thus the cokernel lengths converge, and so do the image lengths.

To compare the two towers, we use a ring $W$ receiving maps from both. Its finite stages will allow us to compute lengths over $X$ for matrices originally defined over $Y$.

Take the integral closure $U$ of $D$ in a finite Galois closure of the fraction field of $R$ over that of $D$. Write $G$ for this Galois group, $h=|G|$. Choose the $D_n$ compatibly in the same algebraic closure and let $T_n$ be the integral closure of $D$ in the compositum of the fraction fields of $U$ and $D_n$. Put

\[
W_n=B_X(T_n),\quad d_n=[T_n:D],\quad W=(\operatorname{colim}_n W_n)^{\wedge},\quad B=B_Y(U).
\]
The maps used below fit into the commutative diagram
\[
\begin{CD}
D @>>> D_n @>>> Y\\
@VVV @VVV @VVV\\
U @>>> T_n @>>> W\\
@. @VVV @|\\
@. W_n @>>> W .
\end{CD}
\]
Here $T_n\to W$ factors through $W_n$, and the right vertical map is obtained by completion.
\smallskip
\noindent\textbf{Lemma 4.2.} The ring $W$ is perfectoid. The maps from $Y$ and $U$ to $W$ agree on $D$ and induce a map from $B$. For $K=\mathfrak m_D^N$ one has $W/KW=\operatorname{colim}_n W_n/KW_n$.

\noindent\textit{Proof.} Put $E=\varinjlim_n W_n$ and $\pi=p^{1/p}\in X$. We first check that completion changes neither the quotients nor the torsion needed for the perfectoid criterion. For $a=\pi$ or $a=p^b$ with $b\ge1$, the $a$-adic completion of $E$ is $W$. Since $E$ is reduced, $E[a]\cap aE=0$. Thus for $j\ge1$ we have
\[
 0\to E[a]\to E/a^jE\xrightarrow{a}E/a^{j+1}E\to E/aE\to0.
\]
Split this sequence at $aE/a^{j+1}E$. Both $E[a]$ and $aE/a^{j+1}E$ have surjective transition maps, so the two short exact sequences remain exact under inverse limits. Recombining them gives
\[
 0\to E[a]\to W\xrightarrow{a}W\to E/aE\to0.
\]
In particular $W/\pi W=E/\pi E$, $W/p^bW=E/p^bE$ and $W[p^\infty]=E[p^\infty]$. The $\pi$-power torsion is the same as the $p$-power torsion. The Frobenius isomorphisms $W_n/\pi W_n\to W_n/pW_n$ and the Frobenius bijections on the torsion ideals pass to $E$ by exactness of filtered colimits, hence to $W$. Now [5, Remark 2.3] gives perfectoidness. Completing the maps $D_n\to W$ gives $Y\to W$, and compatibility on $D$ gives $B\to W$ by universality. Finally $p^N\in K$, so reduction modulo $K$ follows from the case $a=p^N$.

\smallskip
\noindent\textbf{Lemma 4.3.} Fix $K=\mathfrak m_D^N$ and write bars for reduction modulo $K$. Condition \eqref{eq:matrixlimit} holds for
\[
 D_n^\circ=\overline D_n,\quad S_n=\overline W_n,\quad T=\overline Y,\quad
 L_n=d_n^{-1}\lambda_X,\quad L=\lambda_Y.
\]

\noindent\textit{Proof.} Let $V_n$ be the cokernel of the representative over $\overline D_n$. Right exactness and \eqref{eq:10} give
\[
 d_n^{-1}\lambda_X(W_n\otimes_{D_n} V_n)
 =d_n^{-1}[T_n:D_n]\ell_{D_n}(V_n)
 =p^{-nd}\ell_{D_n}(V_n).
\]
The last term is the normalized length of the cokernel over $\overline Y$. Here $D_n$ is regular with residue field $k$ and $[D_n:D]=p^{nd}$.

\smallskip
\noindent\textbf{Proposition 4.4.} For the finite inclusions $A\subseteq D\subseteq R$ above, $h_X(R,M)=h_Y(R,M)$ for every finite length $R$-module $M$. The rings $A$ and $D$ may coincide with different regular coordinates.

\noindent\textit{Proof.}
Choose $K=\mathfrak m_D^N$ with $KM=0$ and a presentation
\[
R^v\xrightarrow{\ \mu\ }R^u\longrightarrow M\longrightarrow0 .
\]
Put $B_0=B/KB$, $\overline{W}_n=W_n/KW_n$, $\overline{W}=W/KW$, and $Y_0=Y/KY$. Choose $0\ne g\in D$ over whose complement $U/D$ is a $G$-torsor. Let $J=\mathfrak a_Y(g)$. For $\sigma\in G$ let $\mu^\sigma$ be the matrix obtained from $\mu$ by applying $\sigma$ to its entries, and put
\[
\nu_n=\bigoplus_{\sigma\in G}\mu^\sigma_{\overline{W}_n}.
\]
Put $r=[U:R]$. The matrices $\mu_{B_0}$ and $\nu_n$ have different sizes, but \eqref{eq:5} and \eqref{eq:10} give the same normalized target length:
\[
 \lambda_Y(B_0^u)=uh\,\ell_D(D/K)
 =d_n^{-1}\lambda_X(\overline W_n^{hu}).
\]
Since $KM=0$ and $G$ fixes $D$, reduction modulo $K$ preserves each cokernel. By \eqref{eq:4},
\[
 \lambda_Y(\operatorname{coker}\mu_{B_0})=r\,h_Y(R,M).
\]
Over $B_X(U)$ each $\sigma$ induces an $X$-linear automorphism carrying the presentation for $\mu$ to that for $\mu^\sigma$. Thus the conjugate cokernels have equal length there. Applying \eqref{eq:4} along $R\subseteq U\subseteq T_n$ gives
\[
 \lambda_X(\operatorname{coker}\mu^\sigma_{\overline W_n})
 =[T_n:U]\,r\,h_X(R,M).
\]
Summing over $G$ and using $h[T_n:U]=d_n$ gives
\begin{equation}\label{eq:13}
 L_n(\operatorname{coker}\nu_n)=r h_X(R,M),\quad
 L(\operatorname{coker}\mu_{B_0})=r h_Y(R,M).
\end{equation}
Both lengths in \eqref{eq:13} are constant in $n$. To compare them, we apply \eqref{eq:quotient-bound} with $P=B_0$ and $P_n=\overline W_n^h$. By Lemma 4.2, $\varinjlim_n P_n=\overline W^h$.

Reducing \eqref{eq:3} modulo $K$ and extending scalars along $B_0\to\overline W$ on the first factor gives
\[
 \phi:\overline W\otimes_{Y_0}B_0\longrightarrow\overline W^h,\quad
 w\otimes b'\longmapsto(w\sigma(b'))_{\sigma\in G}.
\]
By right exactness $J\operatorname{coker}\phi=0$. Put $\nu=\varinjlim_n\nu_n$. The square
\[
\begin{CD}
 \overline W\otimes_{Y_0}B_0^v @>{1\otimes\mu}>> \overline W\otimes_{Y_0}B_0^u\\
 @V{\phi^{\oplus v}}VV @VV{\phi^{\oplus u}}V\\
 \overline W^{hv} @>{\nu}>> \overline W^{hu}
\end{CD}
\]
commutes. Composing the vertical maps with $x\mapsto1\otimes x$ gives the comparison on images and cokernels used after Lemma 4.1. In particular, we need no flatness of $\overline W$ over $Y_0$. It remains to approximate $P_n$ itself.

By Lemma 2.1 with $c=0$, choose $E=(e_1,\ldots,e_m)\subseteq J$ with $\lambda_Y(Y_0/EY_0)$ arbitrarily small. Write $\epsilon_1,\ldots,\epsilon_h$ for the standard basis of $\overline W^h$. Since $J$ kills the cokernel of $\phi$, we can write
\[
 e_j\epsilon_k=\sum_\ell a_{jk\ell}\phi(1\otimes w_\ell),
 \quad a_{jk\ell}\in\overline W,\quad w_\ell\in B_0.
\]
Represent the $e_j$ over a common $\overline D_n$ and let $E_n$ be the ideal they generate in $\overline W_n$. By the definition of the filtered colimit, these finitely many identities hold at all sufficiently large stages. Hence $E_nP_n\subseteq\overline W_n w_n$, where $w_n$ represents the tuple $(\phi(1\otimes w_\ell))_\ell$. Lemma 4.3 applied to the row $(e_1,\ldots,e_m)$ gives
\[
 L_n(P_n/\overline W_n w_n)
 \le h L_n(\overline W_n/E_n)=h\lambda_Y(Y_0/EY_0).
\]
This single estimate applies to both the image and the cokernel. Since the target lengths agree, \eqref{eq:quotient-bound} and additivity give convergence. Equation \eqref{eq:13} now gives $h_X(R,M)=h_Y(R,M)$.

\section{Comparison via roots of the defining equations}\label{sec:roots}

Let $S$ be an unramified complete regular local ring of dimension $d+c$ with residue field $k$. Suppose $p,x_2,\ldots,x_d,f_1,\ldots,f_c$ is a system of parameters and $H=S/(f_1,\ldots,f_c)$ is reduced. Put $A=W(k)[[x_2,\ldots,x_d]]$ and $A^+=A[[f_1,\ldots,f_c]]$. The parameter map $A^+\to S$ is finite by completeness and injective by dimension. Since the parameters form an $S$-regular sequence, Auslander--Buchsbaum gives $S\cong(A^+)^r$ as modules. Reducing modulo $(f_1,\ldots,f_c)$ gives $H\cong A^r$. Use the towers $X$ and $X^+$ of Lemma 2.1 and put $C=B_{X^+}(S)$.

Fix a finite-length $H$-module $M$ and vary the parameters completing $p,f_1,\ldots,f_c$. The quotient $S\to H$ lowers dimension, so Proposition 4.4 does not apply directly. Instead we adjoin roots $t_i^q=f_i$ to $S$. Each resulting ring maps onto $H$ by $t_i\mapsto0$, so the same $M$ can be used at every stage. Proposition 5.2 recovers its length in the limit, and Proposition 5.3 compares the finite stages using Proposition 4.4.

For $q$ a power of $p$, put $F_q=(f_1^{1/q},\ldots,f_c^{1/q})X^+$ and $F_\infty=\bigcup_q F_q$. Fix $K=\mathfrak m_A^N$ and write $Z_q=X^+/(K,F_q)$ and $Z_\infty=X/K$.

\noindent\textbf{Lemma 5.1.} The quotient maps identify $\varinjlim_q Z_q$ with $Z_\infty$. For a finite matrix $\Delta$ over $Z_\infty$ with compatible representatives $\Delta_q$ over $Z_q$, one has
\[
 q^c\lambda_{X^+}(\operatorname{coker}\Delta_q)=\lambda_X(\operatorname{coker}\Delta)
 \quad\text{for all sufficiently large }q.
\]

\noindent\textit{Proof.} The first assertion follows from Lemma 2.1's description of $\rho$, since $p^N\in K$. Represent the entries of a finite matrix at one fixed level modulo $p^N$. For $q=p^n$ sufficiently large, the level-$n$ ring of $X^+$ modulo $(K,F_q)$ is exactly $A_n/KA_n$, since $F_q$ kills each extra variable $f_i^{1/q}$ at this level. Thus both cokernels are computed from the same finite-length $A_n$-module $V_n$. Their weights agree because
\[
 q^c q^{-(d+c)}\ell_{A_n}(V_n)=q^{-d}\ell_{A_n}(V_n).
\]
Any two choices of representatives agree eventually in the filtered system.

\smallskip
\noindent\textbf{Proposition 5.2.} For every finite length $H$-module $M$, along powers $q$ of $p$ one has

\begin{equation}\label{eq:15}
h_X(H,M)=\lim_{q\to\infty}q^c\, \lambda_{X^+}( (C/(f_1^{1/q},\ldots,f_c^{1/q}))\otimes_S M ).
\end{equation}

\noindent\textit{Proof.} Choose $N$ with $KM=0$. We first identify the limit before comparing lengths. As in Lemma 2.1, killing all the chosen roots on $X^+$ and taking the $p$-adic completion gives $X$. The corresponding quotient of $C$ is perfectoid by [2, following Example 2.4.2]. A map from this quotient to a perfectoid ring is precisely a pair of maps from $H$ and $X$ agreeing on $A$. Thus
\begin{equation}\label{eq:16}
 C/\overline{F_\infty C}\cong B_X(H).
\end{equation}
Reducing \eqref{eq:16} modulo $K$ removes the closure since $p^N\in K$. With $P_q=C\otimes_{X^+}Z_q$ we obtain
\[
 \varinjlim_q P_q=C/(KC+F_\infty C)
 \cong B_X(H)/KB_X(H)=:P_\infty.
\]
Apply \eqref{eq:5} to $Z_q$ and Corollary 3.2 to $X/K$. The rank-one calculation in Lemma 5.1 works at every level $q=p^n$, since $Z_q$ comes from $A_n/KA_n$. Hence
\begin{equation}\label{eq:19}
q^c\lambda_{X^+}(P_q)=\lambda_X(P_\infty)=r\,\ell_A(A/K).
\end{equation}
Let $g$ be the discriminant of an $A^+$-basis of $S$. Its specialization is the discriminant of the induced $A$-basis of $H$. Since the generic fiber of $H/A$ is reduced in characteristic zero, it is \'etale, so $g(x,0)\ne0$. Thus $S[1/g]$ is \'etale over $A^+[1/g]$ and Lemma 2.1 gives a finitely generated ideal $E\subseteq\mathfrak a_{X^+}(g)$ with $\lambda_X(X/(K,\rho(E)))$ arbitrarily small.

Present $M$ by $\mu:S^v\to S^u$. For $j=q,\infty$ write
\[
 0\longrightarrow I_j\longrightarrow P_j^u\longrightarrow F'_j\longrightarrow0,
 \quad I_j=\operatorname{im}\mu_{P_j},\quad F'_j=\operatorname{coker}\mu_{P_j}.
\]
Apply Lemma 4.1 with
\[
 D_q^\circ=S_q^\circ=Z_q,\quad T=Z_\infty,\quad
 L_q=q^c\lambda_{X^+},\quad L=\lambda_X.
\]
Lemma 5.1 verifies \eqref{eq:matrixlimit}. Exactness of filtered colimits identifies $I_\infty$ and $F'_\infty$ with the colimits of $I_q$ and $F'_q$. As in Proposition 4.4, we need only approximate $P_q$.

By almost finite generation of $C/p^N$, a finite tuple $w$ in $C$ satisfies $EC\subseteq X^+w+p^NC$. Indeed, take the union of the tuples for the finitely many generators of $E$. The images $w_q$ of $w$ satisfy $EP_q\subseteq Z_qw_q$ since $p^N\in K$. By \eqref{eq:5} and Lemma 5.1 applied to a row generating $E$, for all large $q$ we have
\[
 L_q(P_q/Z_qw_q)\le L_q(P_q/EP_q)
 =r L_q(Z_q/EZ_q)=r\lambda_X(X/(K,\rho(E))).
\]
This bound is arbitrarily small. Apply \eqref{eq:quotient-bound} with $s=v$ for $I_q$ and $s=u$ for $F'_q$. By \eqref{eq:19} the target lengths agree, so additivity gives $L_q(F'_q)\to L(F'_\infty)$. Since $KM=0$, the cokernels are $(C/F_qC)\otimes_S M$ and $B_X(H)\otimes_H M$, proving \eqref{eq:15}.

\smallskip
\noindent\textbf{Proposition 5.3.} For fixed $S,f,H,M$, the value $h_X(H,M)$ is independent of the parameters completing $p,f$.

\noindent\textit{Proof.} Put $S_q=S[t_1,\ldots,t_c]/(t_i^q-f_i:1\le i\le c)$. View $M$ over $S_q$ via $S_q/(t_1,\ldots,t_c)=H$. Fix one tower $Z$ from regular coordinates on $S$. For each $q$ we claim
\begin{equation}\label{eq:21}
q^c\lambda_{X^+}((C/F_q C)\otimes_S M) =h_Z(S_q,M).
\end{equation}
Let $D_q=A[[t_1,\ldots,t_c]]$ with $f_i\mapsto t_i^q$. Then $S_q=S\otimes_{A^+}D_q$. The rings $S$ and $D_q$ are unramified regular and finite over $A^+$. Since $S$ is free of rank $r$ over $A^+$ and $D_q$ is free over $A^+$ on the monomials $t^\alpha$ with $0\le\alpha_i<q$, base change gives
\[
 S_q\simeq S^{q^c}\ \text{as an }S\text{-module},\quad
 S_q\simeq D_q^r\ \text{as a }D_q\text{-module}.
\]
It is local with residue field $k$, since its fiber over the closed point of $S$ is a truncated polynomial algebra. It is \'etale over $S$ after inverting $p\prod_i f_i$, hence reduced by torsion-freeness. Every minimal component dominates both bases. Indeed the nonzero elements of either base are nonzerodivisors.
Let $Z'_q$ be the tower in the regular coordinates $p,x_2,\ldots,x_d,t_1,\ldots,t_c$ of $D_q$. Apply Proposition 4.4 on each minimal component, once to $A^+\subseteq S$ and once to $A^+\subseteq D_q$, and sum by \eqref{eq:9}. We get
\[
h_Z(S_q,M)=h_{X^+}(S_q,M)=h_{Z'_q}(S_q,M).
\]
Identifying $t_i$ with $f_i^{1/q}$ identifies $Z'_q$ with $X^+$. We have $S_q\otimes_{D_q}Z'_q=S\otimes_{A^+}X^+$ under this identification, so its perfectoidization is $C$. The underlying rings agree, but the finite levels used to normalize length differ. For any module $N$ on this common tower killed by a power of $\mathfrak m_{A^+}$, the two normalizations satisfy
\begin{equation}\label{eq:22}
\lambda_{Z'_q}(N)=q^c\lambda_{X^+}(N).
\end{equation}
Write $q=p^e$ and let $P_n,P'_n$ denote the level-$n$ rings of $X^+,Z'_q$, respectively. The $p$- and $x_i$-roots agree at level $n$, while $t_i^{1/p^n}=f_i^{1/p^{n+e}}$. Thus
\[
 P_n\subseteq P'_n=P_n[f_i^{1/p^{n+e}}:1\le i\le c]\subseteq P_{n+e}.
\]
The first extension is free of rank $q^c$ with unchanged residue field. For a finite-length $P_n$-module $V$, a composition series therefore gives
\[
 \ell_{P'_n}(P'_n\otimes_{P_n}V)=q^c\ell_{P_n}(V).
\]
Both normalizations divide by $p^{n(d+c)}$. The finite-level reduction in Section~\ref{sec:length} now gives \eqref{eq:22}. Since each $t_i$ kills $M$, we have $C\otimes_{S_q}M\cong(C/F_q C)\otimes_S M$. This proves \eqref{eq:21}. Its right side is independent of $x$, so \eqref{eq:15} gives the assertion.

\section{Passage to a minimal component and proof of Theorem A}\label{sec:component}

The formula \eqref{eq:9} sums the contributions of all minimal components. To isolate $R$, we use an element $t$ that vanishes on the other components and compare two modules that become identical modulo $t$.

\smallskip
\noindent\textbf{Proposition 6.1.} In the setting of Section 5 let $R=H/\mathfrak p$ be a minimal prime quotient. For every finite length $R$-module $M$ the number $h_X(R,M)$ is independent of the parameters completing $p,f$.

\noindent\textit{Proof.} Choose $t\in\mathfrak m_H$ nonzero on $R$ and zero on every other component. If there are other minimal primes, take the product of one element from each outside $\mathfrak p$. Otherwise any nonzero element of $\mathfrak m_R$ works since $H=R$. Complete its image to a system of parameters $t,\textbf{\emph{u}}$ of $R$, raising the entries of 
$\textbf{\emph{u}}=(u_2,\ldots,u_d)$ to powers so that $(\textbf{\emph{u}})M=0$.

Over the one-dimensional ring $\overline R=R/(\textbf{\emph{u}})$, choose an exact sequence $0\to V\to F\to M\to0$ with $F=\overline R^a$. Regard
\[
 M_1=F/tV,\quad M_0=F/tF
\]
as $H$-modules via $H\to R$. Since $t$ is a parameter of $\overline R$, $M_0$ has finite length. So does $M_1$, since $\ker(M_1\to M_0)=tF/tV$ is a quotient of $M$. We claim
\begin{equation}\label{eq:23}
 h_X(R,M)=h_X(H,M_1)-h_X(H,M_0).
\end{equation}
For any other minimal component $H'=H/\mathfrak p'$ we have $t=0$ in $H'$. Hence
\[
 H'\otimes_H M_1\cong H'\otimes_H F\cong H'\otimes_H M_0.
\]
These terms cancel in \eqref{eq:9}. It remains to compute the difference on $R$.

Put $B=B_X(R)$, $C=B/(\textbf{\emph{u}})B$ and $D=\operatorname{im}(C\otimes_{\overline R}V\to C^a)$. The image of $C\otimes_{\overline R}tV$ in $C^a$ is $tD$. Thus right exactness identifies $B\otimes_R M$, $B\otimes_R M_1$ and $B\otimes_R M_0$ with $C^a/D$, $C^a/tD$ and $C^a/tC^a$, respectively. Apply the snake lemma to
\[
\begin{CD}
 0 @>>> D @>>> C^a @>>> C^a/D @>>> 0\\
 @. @V{t}VV @V{t}VV @VV{t}V @.\\
 0 @>>> tD @>>> C^a @>>> C^a/tD @>>> 0 .
\end{CD}
\]
Since $D\xrightarrow{t}tD$ is surjective, the kernel of the right vertical map is the image of $(0:_C t)^a$ under $C^a\to C^a/D$. Its cokernel is $C^a/tC^a$. We obtain
\begin{equation}\label{eq:24}
 (0:_C t)^a\longrightarrow B\otimes_R M
 \xrightarrow{t} B\otimes_R M_1
 \longrightarrow B\otimes_R M_0\longrightarrow0.
\end{equation}
The Koszul sequence for adjoining $t$ gives
\[
 \mathrm H_1(\mathbf u,t;B)\longrightarrow C\xrightarrow{t}C.
\]
Choose $0\ne g\in A$ such that $R[1/g]$ is finite \'etale over $A[1/g]$. By [2, Corollary 4.0.4, $n=0$], the first term is $g$-almost zero. Since it is killed by the parameter ideal, its normalized length is zero by [2, Proposition 4.0.10]. Hence $\lambda_X(0:_C t)=0$. Additivity in \eqref{eq:24} proves \eqref{eq:23}, and Proposition 5.3 applies to both terms on the right.

For $M=R/I$ take $(\textbf{\emph{u}})\subseteq I$ and $F=\overline R$. Then
\begin{equation}\label{eq:26}
 e_{\mathrm{perfd}}^{\textbf{\emph{x}}}(I;R)
 =h_X(H,R/((\textbf{\emph{u}})+tI))-h_X(H,R/(\textbf{\emph{u}},t)).
\end{equation}

\noindent\textit{Proof of Theorem A.}\ For $d=1$ there are no further parameters to compare. Assume $d>1$. We use the same copy of $W(k)$ for the two normalizations. Indeed a Teichm\"uller representative is determined modulo arbitrarily high powers of the maximal ideal by lifting sufficiently deep residue roots and taking the corresponding powers. Completeness gives uniqueness, and Witt expansions give agreement on $W(k)$. Take a surjection
\[
\begin{gathered}
S=W(k)[[X_2,\ldots,X_d,Y_2,\ldots,Y_d,U_1,\ldots,U_s]] \twoheadrightarrow R , \\[3pt]
 X_i\mapsto x_i,\quad Y_i\mapsto y_i .
\end{gathered}
\]
The extra variables map to enough generators of the maximal ideal. Put $c=\dim S-d$ and fix the variables $X_i$ first. Write $A_x=W(k)[[X_2,\ldots,X_d]]$ and denote the remaining variables by $V_j$, their images by $v_j$. Each $v_j$ is integral over $A_x$. Its monic minimal polynomial $F_j$ over the fraction field has coefficients in $A_x$ by normality.
The finite domain $A_x[v_j]\cong A_x[T]/(F_j)$ is local by henselianity. The image of $v_j$ in its Artinian closed fiber is nilpotent, so $\overline F_j$ divides a power of $T$. Being monic, it is itself a power of $T$. Put
\[
f_j^x=F_j(V_j),\quad H_x=S/(f_1^x,\ldots,f_c^x).
\]
Successive Weierstrass division makes $H_x$ finite free over $A_x$. Its generic fiber is a tensor product of finite separable field extensions, since the characteristic there is zero. Thus the generic fiber is reduced and torsion-freeness gives reducedness of $H_x$. The kernel of $H_x\to R$ is a minimal prime, by incomparability over the zero prime of $A_x$. Construct $H_y$ in the same way.
Take lifts $z_2,\ldots,z_d$ of a system of parameters of
\[
S/((p,f^x)\cap(p,f^y)).
\]
This quotient has dimension $d-1$ since its spectrum is the union of the spectra of $H_x/pH_x$ and $H_y/pH_y$. Thus $p,z_2,\ldots,z_d$ is a system of parameters on $H_x$, $H_y$ and $R$, even over a finite residue field. Apply Proposition 6.1 to $H_x$ with $x,z$ and to $H_y$ with $z,y$. The images of the $z_i$ in $R$ agree, so both comparisons use the same intermediate tower $Z_R$. Hence
\begin{equation}\label{eq:27}
h_X(R,M)=h_{Z_R}(R,M)=h_Y(R,M).
\end{equation}

\section{Multiplicity, signature and regular covers}\label{sec:applications}

For an ideal $I$ primary to the maximal ideal, the definition of perfectoid Hilbert-Kunz multiplicity and \eqref{eq:27} give

\[
e_{\mathrm{perfd}}^{\textbf{\emph{x}}}(I;R)= e_{\mathrm{perfd}}^{\textbf{\emph{y}}}(I;R) \quad(\sqrt I=\mathfrak m_R).
\]

By [2, Proposition 4.0.23], the signature is given by the following infimum over pairs of ideals of finite colength, allowing $J=R$ with $h_X(R,0)=0$.

\[
s_{\mathrm{perfd}}^{\textbf{\emph{x}}}(R) =\inf_{I\subsetneq J} \frac{h_X(R,R/I)-h_X(R,R/J)}{\ell_R(J/I)} .
\]

By \eqref{eq:1} each numerator is independent of the parameters, hence so is the infimum.

The finite-length module formula also gives a direct proof via Matlis duality. Let $E$ be the injective hull of $k$, choose a socle generator $e$, and set $B=B_X(R)$. Since $R$ is complete, tensor--Hom adjunction and Matlis duality give
\[
 \operatorname{Hom}_R(B\otimes_R E,E)
 \cong\operatorname{Hom}_R(B,\operatorname{End}_R E)
 \cong\operatorname{Hom}_R(B,R).
\]
The map corresponding to $\phi:B\to R$ sends $b\otimes e$ to $\phi(b)e$. Since $E$ is a cogenerator, $b\otimes e\ne0$ if and only if some $\phi(b)$ is a unit. Rescaling $\phi$ then gives a retraction of $1\mapsto b$. Thus
\[
 B/\mathcal I_X\cong\operatorname{im}(B\to B\otimes_R E,\ b\mapsto b\otimes e).
\]
Write $E_j=0:_E\mathfrak m_R^j$ and identify $k$ with $Re$. Each $E_j$ has finite length by Matlis duality, and $E=\bigcup_j E_j$. We claim
\[
s_{\mathrm{perfd}}^{\textbf{\emph{x}}}(R)= \lim_j(h_X(R,E_j)-h_X(R,E_j/k)).
\]
Indeed, tensoring $k\hookrightarrow E_j\twoheadrightarrow E_j/k$ with $B$ gives
\[
 0\to I_j\to B\otimes_R E_j\to B\otimes_R(E_j/k)\to0,
 \quad I_j=\operatorname{im}(B\otimes_R k\to B\otimes_R E_j).
\]
Each difference equals $\lambda_X(I_j)$. The maps $I_j\to I_{j+1}$ are surjective because all $I_j$ are images of the same module $B\otimes_R k$. Exactness of filtered colimits gives $\varinjlim_j I_j\cong B/\mathcal I_X$. The claim follows by [2, Proposition 2.2.6], and Theorem A makes each difference independent of the parameters.

We illustrate the component formula first and then use a regular cover to compute both invariants.

Let $k$ be any perfect field of characteristic $p$. Consider

\[
S=W(k)[[u,v]],\quad R=S/(v^2-pu),\quad H=S/(v(v^2-pu)),\quad I=\mathfrak m_R .
\]

The polynomial $v^2-pu$ is Eisenstein at $p$ over $W(k)[[u]]$. The ring $R$ has dimension two and embedding dimension three, and $R/pR$ is nonreduced. The branches of $H$ are $R$ and $S/(v)$. Both $x=u$ and $y=u+v$ work, since setting $p$ and either parameter equal to zero leaves the relation $v^3=0$.

In \eqref{eq:26} take $t=v$ and $\textbf{\emph{u}}=(w)$ with $w=p+u$. Since $R/(w,v)\cong W(k)/(p^2)$, the pair $v,w$ is a system of parameters. For either tower $\Theta$ we obtain
\begin{equation}\label{eq:28}
 e_{\mathrm{perfd}}^\Theta(\mathfrak m_R;R)
 =h_\Theta(H,R/((w)+v\mathfrak m_R))-h_\Theta(H,R/(w,v)).
\end{equation}
On the branch $S/(v)$ both modules restrict to $R/(w,v)$. On $R$ their difference in normalized length gives the contribution of the residue field by \eqref{eq:24}.

Suppose $R\subseteq T$ is a finite local extension of domains with $T$ regular, residue field $k'$, and $r=[T:R]$. For each tower $X$ and every finite length $R$-module $M$,

\begin{equation}\label{eq:29}
h_X(R,M)=\frac{[k':k]}{r}\,\ell_T(T\otimes_R M).
\end{equation}

Put $V=T\otimes_R M$ and use the residue field extension $A'\subseteq T$ and tower $X'$ of \eqref{eq:2}. By \eqref{eq:4}, \eqref{eq:2} and Corollary 3.3 over $A'$ with $D_0=T$,
\[
 r h_X(R,M)=\lambda_X(B_X(T)\otimes_T V)
 =[k':k]\,h_{X'}(T,V)=[k':k]\,\ell_T(V).
\]
This calculation requires no \'etaleness assumption in codimension one.

For $n\ge2$ put

\[
\begin{gathered}
R_n=W(k)[[u,v]]/(v^n-pu),\quad T=W(k)[\pi][[z]],\quad \pi^n=p,\\[3pt]
 u\mapsto z^n,\quad v\mapsto\pi z.
\end{gathered}
\]

The coefficient extension is Eisenstein. The equation defining $R_n$ is Eisenstein at $p$ as a polynomial in $v$. The map is injective by incomparability over $W(k)[[u]]$. The two rings have ranks $n$ and $n^2$ over this base. Hence the degree is $n$ and the residue fields agree.

For $I=(p^a,u^b,v^j)$ with $a,b,j\ge1$, its extension is $(\pi^{na},z^{nb},\pi^jz^j)$. In the filtration by powers of $z$ there are initially $nb$ levels each of length $na$. At levels at least $j$, remove all terms of $\pi$-degree at least $j$. Writing $x_+=\max(x,0)$, \eqref{eq:29} gives

\begin{equation}\label{eq:30}
e_{\mathrm{perfd}}^{\textbf{\emph{x}}}(I;R_n) =\frac{n^2ab-(na-j)_+(nb-j)_+}{n}.
\end{equation}

Take $a=b=j=1$ for the maximal ideal. The hypersurface is Gorenstein. The parameter quotient by $(p,u)$ has socle generated by $v^{n-1}$. By \eqref{eq:29} the parameter ideal has value $n$, and by \eqref{eq:30} adjoining this socle generator gives $n-1/n$. The Gorenstein formula in [2, Proposition 4.0.23] gives

\[
e_{\mathrm{perfd}}^{\textbf{\emph{x}}}(R_n)=2-\frac{1}{n},\quad s_{\mathrm{perfd}}^{\textbf{\emph{x}}}(R_n)=\frac{1}{n}.
\]

For the corresponding values in type A, see [2, Corollary 6.3.2]. The calculation above also covers $p\mid n$.

We can now check the two terms of \eqref{eq:28} separately. For $n=2$ put $V=W(k)[\pi]$. Modulo $w$ we have $T/wT=V\oplus Vz$ with $z^2=-\pi^2$. In this basis,
\[
 v\mathfrak m_R(T/wT)=\pi^4V\oplus\pi^3Vz,\quad
 v(T/wT)=\pi^3V\oplus\pi Vz.
\]
The quotient lengths are $7$ and $4$. By \eqref{eq:29} the $R$-branch contributes $7/2$ and $2$, respectively. On $S/(v)$ both quotients have length $2$, so Corollary 3.3 gives the same contribution $2$ to each term. Thus \eqref{eq:9} gives $11/2-4=3/2$, as predicted by \eqref{eq:30}.

\section*{Acknowledgments}
The authors used OpenAI's ChatGPT and Codex, to explore and check arguments, search for
references, and draft and revise the exposition.  The authors take responsibility for the mathematics
and the exposition.

\section*{Funding}
This research was partially supported by the National Natural
Science Foundation of China (12571035, 12671053).

\section*{References}
\small
\noindent [1] B. Bhatt and P. Scholze, Prisms and prismatic cohomology, Ann. Math. 196 (2022), 1135--1275.

\noindent [2] H. Cai, S. Lee, L. Ma, K. Schwede and K. Tucker, Perfectoid signature, perfectoid Hilbert-Kunz multiplicity, and an application to local fundamental groups, Invent. Math. 244 (2026), 357--454.

\noindent [3] M. Hochster and C. Huneke, Tight closure, invariant theory, and the Brian\c{c}on-Skoda theorem, J. Amer. Math. Soc. 3 (1990), no. 1, 31--116.

\noindent [4] C. Huneke and G. Leuschke, Two theorems about maximal Cohen-Macaulay modules, Math. Ann. 324 (2002), 391--404.

\noindent [5] R. Ishizuka, A calculation of the perfectoidization of semiperfectoid rings, Nagoya Math. J. 255 (2024), 742--759.

\noindent [6] E. Kunz, Characterizations of regular local rings of characteristic $p$, Amer. J. Math. 91 (1969), 772--784.

\noindent [7] P. Monsky, The Hilbert-Kunz function, Math. Ann. 263 (1983), 43--49.

\noindent [8] P. Scholze, Perfectoid spaces, Publ. Math. IH\'ES 116 (2012), 245--313.

\noindent [9] K. Watanabe and K. Yoshida, Hilbert-Kunz multiplicity and an inequality between multiplicity and colength, J. Algebra 230 (2000), 295--317.

\noindent [10] H. Cai, A. Fayolle, L. Ma, K. Schwede, I. Smirnov, K. Tucker and J. Waldron, Perfectoid pure and signature pairs, arXiv:2610.22059 (2026).

\noindent [11] G. Faltings, Almost \'etale extensions, Ast\'erisque 279 (2002), 185--270.

\noindent [12] K. Shimomoto, The Frobenius action on local cohomology modules in mixed characteristic, Compos. Math. 143 (2007), 1478--1492.

\noindent [13] O. Gabber and L. Ramero, Almost ring theory, Lecture Notes in Mathematics 1800, Springer, Berlin, 2003.

\noindent [14] K. Tucker, $F$-signature exists, Invent. Math. 190 (2012), 743--765.
\end{document}